\pdfoutput=1
\documentclass[11pt]{article}
\usepackage[letterpaper,margin=1in]{geometry}
\usepackage[T1]{fontenc}
\usepackage{lmodern}
\usepackage{graphicx}
\usepackage{amsmath,amssymb,amsthm}
\usepackage{booktabs}
\usepackage{array}
\usepackage[labelfont=bf,labelsep=period,font=small]{caption}
\usepackage{xcolor}
\usepackage{pgfplots}
\pgfplotsset{compat=1.18}
\usepackage{xspace}
\usepackage[hidelinks]{hyperref}

\definecolor{vizCobalt}{HTML}{1A6BFF}   % Hero vibrant cobalt
\definecolor{vizNavy}{HTML}{0E2A5C}     % Deep ink navy
\definecolor{vizTeal}{HTML}{0D8A9C}     % Cool ocean teal
\definecolor{vizSky}{HTML}{4FA3FF}      % Crisp sky blue
\definecolor{vizIndigo}{HTML}{5658DD}   % Periwinkle indigo
\definecolor{vizMist}{HTML}{C6D8F0}     % Calm mist blue (baseline)
\definecolor{vizSlate}{HTML}{8A99B0}    % Muted cool slate
\definecolor{vizInk}{HTML}{222222}      % Warm charcoal primary ink
\definecolor{vizMuted}{HTML}{6A7382}    % Muted label/tick ink
\definecolor{vizBorder}{HTML}{DDE3EC}   % Hairline border/axis rule
\definecolor{vizGrid}{HTML}{ECEFF4}     % Subtle horizontal gridline
\definecolor{vizSurface}{HTML}{F7F9FC}  % Soft blue-tinted card surface

\pgfplotsset{
  dls axis/.style={
    axis lines*=left,
    axis x line*=bottom,
    y axis line style={draw=none},
    x axis line style={draw=vizBorder, line width=0.6pt},
    tick style={draw=none},
    ymajorgrids=true,
    xmajorgrids=false,
    grid style={solid, line width=0.45pt, draw=vizGrid},
    tick label style={font=\footnotesize, text=vizMuted},
    label style={font=\small, text=vizInk},
    title style={font=\small, text=vizInk, yshift=2pt},
    legend style={
      draw=none, fill=none,
      font=\footnotesize, text=vizInk,
      cells={anchor=west},
    },
  },
}

\makeatletter
\newdimen\dls@xL \newdimen\dls@xR \newdimen\dls@yB \newdimen\dls@yT
\newdimen\dls@w  \newdimen\dls@h  \newdimen\dls@r
\def\pgf@plot@ybar@handler#1{%
  \pgfkeysvalueof{/pgf/at begin bar}%
  \pgf@process{#1}%
  \dls@yT=\pgf@y
  \expandafter\dls@w\pgfplotbarwidth@\relax
  \dls@xL=\pgf@x
  \advance\dls@xL by-.5\dls@w
  \advance\dls@xL by\pgfplotbarshift@\relax
  \dls@xR=\dls@xL
  \advance\dls@xR by\dls@w
  \begingroup\pgfplotyzerolevelstreamnext\endgroup
  \dls@yB=\pgf@x
  \dls@h=\dls@yT
  \advance\dls@h by-\dls@yB
  \ifdim\dls@h>0.1pt
    \dls@r=1.8pt
    \ifdim\dls@h<\dls@r \dls@r=\dls@h \fi
    \ifdim.5\dls@w<\dls@r \dls@r=.5\dls@w \fi
    \pgfpathmoveto{\pgfqpoint{\dls@xL}{\dls@yB}}%
    \pgfpathlineto{\pgfqpoint{\dls@xL}{\dimexpr\dls@yT-\dls@r\relax}}%
    \pgfpathquadraticcurveto{\pgfqpoint{\dls@xL}{\dls@yT}}{\pgfqpoint{\dimexpr\dls@xL+\dls@r\relax}{\dls@yT}}%
    \pgfpathlineto{\pgfqpoint{\dimexpr\dls@xR-\dls@r\relax}{\dls@yT}}%
    \pgfpathquadraticcurveto{\pgfqpoint{\dls@xR}{\dls@yT}}{\pgfqpoint{\dls@xR}{\dimexpr\dls@yT-\dls@r\relax}}%
    \pgfpathlineto{\pgfqpoint{\dls@xR}{\dls@yB}}%
    \pgfpathclose
  \fi
  \pgfkeysvalueof{/pgf/at end bar}%
}
\makeatother

\newtheorem{proposition}{Proposition}
\newtheorem{lemma}[proposition]{Lemma}
\theoremstyle{remark}
\newtheorem{remark}[proposition]{Remark}

\newcommand{\R}{\mathbb{R}}
\newcommand{\Sym}{\mathcal{S}}
\newcommand{\tr}{\operatorname{tr}}
\newcommand{\vecop}{\operatorname{vec}}
\newcommand{\inner}[2]{\langle #1, #2\rangle}
\newcommand{\lmax}{\lambda_{\max}}
\newcommand{\Pspd}{\mathcal{P}_{+}}
\newcommand{\QPB}{\mathrm{QPB}}
\newcommand{\DNN}{\mathrm{DNN}}
\newcommand{\DNNp}{\mathrm{DNN}^{+}}
\newcommand{\GL}{\mathrm{GL}}
\newcommand{\LAP}{\mathrm{LAP}}
\newcommand{\cognac}{\texttt{cognac}\xspace}
\newcommand{\candor}{\texttt{candor}\xspace}

\title{An extended doubly nonnegative bound\\ for the quadratic assignment problem}
\author{Nathan W. Brixius\thanks{\href{mailto:nathan.brixius@airbnb.com}{\texttt{nathan.brixius@airbnb.com}}}}
\date{}

\begin{document}
\maketitle
\begingroup\renewcommand\thefootnote{}\footnote{Submitted December 6, 2026.}\addtocounter{footnote}{-1}\endgroup

\begin{abstract}
We introduce $\DNNp$, an extended doubly nonnegative (DNN) lower bound for the
quadratic assignment problem (QAP) that tightens the semidefinite relaxation of
Zhao, Karisch, Rendl, and Wolkowicz. $\DNNp$ combines regional triangle
inequalities, an any-iterate lower-bound certificate, and cutting-plane
projections integrated directly into an alternating direction method of
multipliers (ADMM). At the root, $\DNNp$ closes 25\% to 33\% of the remaining
DNN gap on large QAPLIB grid problems and 82\% to 99.5\% on Taillard's
clustered \texttt{tai}$n$\texttt{b} problems, each in under an hour on a single
core. Within branch and bound, parent-to-child warm starting reduces child
iterations by factors of $3.7\times$ to $5.3\times$, and cut-pool inheritance
raises child fathoming rates while roughly halving child iterations.
\end{abstract}

% =========================================================================
\section{Introduction}
% =========================================================================

The quadratic assignment problem (QAP) in ``Koopmans--Beckmann'' form is to
\[
  \min_{\pi}\ \sum_{i=1}^n\sum_{k=1}^n a_{ik}\,b_{\pi(i),\pi(k)}
  + \sum_{i=1}^n c_{i,\pi(i)},
\]
where $a_{ik}$ is the flow between facilities $i$ and $k$, $b_{jl}$ is the
distance between locations $j$ and $l$, $c_{ij}$ is the fixed cost of assigning
facility $i$ to location $j$, and $\pi(i) = j$ if facility $i$ is assigned to
location $j$. In matrix form,
\begin{equation}\label{eq:qap}
  \begin{array}{rl}
  \mathrm{QAP}(A,B,C): & \min\ \tr(AXB^T + C)X^T\\
  & \ \text{s.t.}\ \ X\in\Pi,
  \end{array}
\end{equation}
where $\Pi$ is the set of $n\times n$ permutation matrices. Standard benchmark
instances are collected in QAPLIB \cite{qaplib}; for surveys see
\cite{burkardsurvey,loiola}.

The QAP is NP-hard and remains one of the most challenging discrete
optimization problems to solve to proven optimality. Exact algorithms are
almost exclusively branch-and-bound (B\&B) methods, whose effectiveness is
governed by three properties of the lower bound: its tightness, its
computational cost per node, and how much work can be reused from a parent node
to its children. The classical Gilmore--Lawler bound ($\GL$)
\cite{gilmore,lawler} is inexpensive but weak for moderate and large $n$.
Bounds based on eigenvalues \cite{hrw}, convex quadratic programming ($\QPB$)
\cite{ab01}, the level-2 reformulation--linearization technique (RLT2)
\cite{datenagi}, and semidefinite programming (SDP) \cite{zkrw} provide
progressively stronger (though not strictly nested) and more expensive
relaxations. Among bounds computable for $n \ge 30$, the tightest come from
the doubly nonnegative (DNN) relaxation of Zhao, Karisch, Rendl, and Wolkowicz
\cite{zkrw}: the facially reduced SDP relaxation of the lifted rank-one matrix
$yy^T$, $y = (1, \vecop(X))$, augmented with ``gangster'' zero constraints and
elementwise nonnegativity. First-order splitting and Lagrangian methods made
this relaxation tractable for $n = 30$ to $60$, notably the ADMM of Oliveira,
Wolkowicz, and Xu \cite{owx}, the restricted Peaceman--Rachford splitting
method (rPRSM) of Graham et al.\ \cite{graham}, and the bisection--projection
(BBCPOP) and Newton-bracketing (NB) methods for the Lagrangian-DNN relaxation
\cite{bbcpop,kkt}. Fujii et al.\ \cite{fujii} deployed the Lagrangian-DNN
bound at every node of a parallel supercomputer search to solve \texttt{tai30a}, \texttt{tai35b},
\texttt{tai40b}, and \texttt{sko42}. For the remaining large open QAPLIB instances, however, the
best published single-node (root) lower bounds had plateaued at the value of
this single relaxation, with tighter global bounds available only through
branching.

In this paper we extend the DNN relaxation in two complementary directions: we
make the bound \emph{stronger} by adding a new family of valid linear
inequalities, and we make it \emph{faster} to compute and reuse inside branch
and bound. Four ingredients combine to form our bound, which we denote $\DNNp$:
\begin{enumerate}
\item \emph{Regional triangle inequalities} (Section~\ref{sec:cuts}). For any
  subset $S$ of locations, the indicator $z_i^S = \sum_{a\in S} x_{ia}$ that
  facility $i$ is placed in $S$ is binary, and its first and second moments are
  linear functions of the lifted matrix $Y$. The triangle inequalities of the
  Boolean quadric polytope \cite{padberg} on these regional moments are valid
  for the QAP and strictly strengthen the DNN relaxation. When the regions
  $S$ are chosen so that the distance matrix $B$ decomposes into their cut
  semimetrics---exact for Manhattan grids and approximate for Taillard's
  clustered \texttt{tai}$n$\texttt{b} distances---the inequalities constrain the exact aggregates
  entering the objective. By contrast, entrywise triangle inequalities on $Y$
  itself yield almost no improvement.
\item \emph{Any-iterate certified lower bounds} (Section~\ref{sec:cert0}).
  Because first-order iterates are neither primal feasible nor dual optimal,
  Graham et al.\ \cite{graham} introduced a trace-penalized dual lower bound
  valid at any multiplier iterate (used in the same form for graph
  partitioning in \cite{dmswz}). Building on \cite{graham}, we evaluate this
  bound at the multiplier implied by the semidefinite projection step---negative
  semidefinite on the minimal face by construction, avoiding an extra
  eigendecomposition---realize an unimplemented polyhedral strengthening
  remarked in \cite{graham} via a two-level Gilmore--Lawler computation, and
  incorporate backward-error floating-point safety margins based on Rump's
  Cholesky criterion \cite{rump}. Every check yields a valid lower bound in
  exact arithmetic (safeguarded numerically in double precision), so a B\&B
  node solve stops as soon as it clears the cutoff, long before convergence.
\item \emph{Cutting-plane ADMM in moment space} (Section~\ref{sec:cpadmm}).
  Following the cutting-plane ADMM of de Meijer et al.\ \cite{dmswz} for graph
  partitioning, we enforce the regional inequalities directly inside the
  polyhedral ADMM step using Dykstra's algorithm \cite{dykstra}. Exploiting the
  regional structure, Dykstra sweeps operate on the small regional moment
  matrices rather than the full lifted matrix, adding only 4\% to 13\% per
  iteration while reaching a target bound roughly five times faster than
  subgradient outer rounds. Moreover, the projection multipliers extend the
  certificate directly so that every intermediate iterate with cuts remains
  certified.
\item \emph{Parent-to-child warm starting and cut-pool inheritance}
  (Section~\ref{sec:bnb}). At each B\&B child, the ADMM starts from the
  parent's folded dual multiplier and conditioning-inspired primal initializer
  and inherits all active regional inequalities whose facilities remain free.
  Even an unfathomed parent therefore equips its children, reducing child
  iterations to fathom by $3.7\times$ to $5.3\times$ via warm starts with
  penalty adjustment and raising child fathoming from 95 to 127 of 136 children
  across our test nodes via inherited cuts.
\end{enumerate}

The bound was developed for a branch-and-bound solver descended from
\cite{ba01,abgl}. That complete B\&B algorithm---its node bounding policy,
branching rules, tree-size estimator, parallel cloud implementation, and
optimality proofs for \texttt{tho40}, \texttt{wil50}, \texttt{tai50b}, \texttt{tai60b}, and \texttt{sko42} (proving optimal
several values listed here as ``best known'')---is the subject of a companion
paper \cite{companion}. Here we focus exclusively on the mathematics,
implementation, certification, and computational behavior of $\DNNp$.
Section~\ref{sec:dnn} reviews the facially reduced DNN relaxation and its ADMM
splitting. Section~\ref{sec:cert0} derives the any-iterate certified bound and
our fast iteration kernels. Section~\ref{sec:cuts} introduces regional triangle
inequalities, proves strict separation from DNN, specifies region families for
grid and clustered instances, and develops the certified cutting-plane ADMM.
Section~\ref{sec:bnb} treats warm starting, cut inheritance, and B\&B subtree
effects. Section~\ref{sec:results} presents root bound comparisons across
small, medium, and large QAPLIB benchmarks, and Section~\ref{sec:concl}
concludes. Floating-point safety margins and validation studies are detailed in
Appendices~\ref{sec:fp} and~\ref{sec:validation}.

\paragraph{Notation.} We write $\tr(\cdot)$ for the trace of a matrix,
$\inner{A}{B} = \tr(AB^T)$ for the matrix inner product, $A\otimes B$ for the
Kronecker product, $\vecop(A)$ for column-stacked vectorization, $e$ for the
vector of ones, $\Sym^N$ for the symmetric $N\times N$ matrices, and
$\lmax(\cdot)$ for the largest eigenvalue of a symmetric matrix. For
convenience, the name of an optimization problem, such as $\mathrm{QAP}(A,B,C)$
or $\DNN(A,B,C)$, also denotes its optimal value (with the subproblem constant
shift $s$ included where stated).

% =========================================================================
\section{The DNN relaxation}\label{sec:dnn}
% =========================================================================

Consider a node of a branch-and-bound tree at which $n - m$ assignments have
been fixed, leaving $m$ free facilities and $m$ free locations. The resulting
subproblem is a QAP \eqref{eq:qap} of order $m$ with reduced flow and distance
matrices $A, B \in \R^{m\times m}$, a linear cost matrix $C \in \R^{m\times m}$
collecting interactions with the fixed assignments, and an accumulated constant
shift $s$. For $X \in \Pi$, let $x = \vecop(X^T) \in \{0,1\}^{m^2}$ be ordered
so that $x_{ij}$ (facility $i$ assigned to location $j$) occupies lifted index
$1 + im + j$ (with 0-based local indices $i,j \in \{0,\dots,m-1\}$). Setting
$y = (1, x)^T \in \R^N$ with $N = m^2 + 1$, define the symmetric lifted cost
matrix $L \in \Sym^N$ by
\begin{equation}\label{eq:L}
  L_{(ij),(kl)} = \tfrac{1}{2}(a_{ik}b_{jl} + a_{ki}b_{lj}), \qquad
  L_{0,(ij)} = L_{(ij),0} = \tfrac{1}{2} c_{ij}, \qquad
  L_{00} = 0.
\end{equation}
Then for every permutation matrix $X \in \Pi$,
\[
  \inner{L}{yy^T}
  \;=\; \sum_{i,j,k,l} a_{ik} b_{jl} x_{ij} x_{kl} + \sum_{i,j} c_{ij} x_{ij}
  \;=\; \tr(AXB^T + C)X^T,
\]
giving the subproblem objective (excluding $s$) for arbitrary $A$ and $B$,
symmetric or not.

\paragraph{Facial reduction and ADMM splitting.}
Because every permutation matrix satisfies $Xe = X^T e = e$, the vector
$y = (1, x)^T$ lies in the null space of a fixed linear map, so every lifted
permutation $Y = yy^T$ has its range contained in a subspace of dimension
$K = (m-1)^2 + 1$. Following Zhao, Karisch, Rendl, and Wolkowicz \cite{zkrw},
let $V \in \R^{N\times K}$ have orthonormal columns spanning this minimal face,
formed by normalizing
\[
  V \;=\; \begin{pmatrix} 1 & 0 \\ e/m & V_m \otimes V_m \end{pmatrix},
\]
where the columns of $V_m \in \R^{m\times (m-1)}$ form an orthonormal basis of
$e^\perp$. Every lifted permutation then satisfies $Y = VRV^T$ for some
$R \in \Sym^K$ with $R \succeq 0$. The facially reduced doubly nonnegative
relaxation is
\begin{equation}\label{eq:dnn}
  \begin{array}{rl}
  \DNN(A,B,C) = s + \min & \inner{L}{Y}\\
  \text{s.t.} & Y = VRV^T,\quad R \succeq 0,\quad Y_{00} = 1,\\
              & \mathcal{G}(Y) = 0,\quad 0 \le Y \le 1,
  \end{array}
\end{equation}
where $\mathcal{G}$ extracts the ``gangster'' entries $Y_{(ij),(il)}$
($l \ne j$) and $Y_{(ij),(kj)}$ ($k \ne i$), which vanish for every permutation
since each facility receives one location and each location hosts one facility.
Every $Y$ feasible for \eqref{eq:dnn} automatically satisfies the face and
gangster identities
\begin{equation}\label{eq:dnn-id}
  Y_{0,(ij)} = Y_{(ij),(ij)}, \qquad
  \sum_{l} Y_{(ij),(kl)} = Y_{0,(ij)}, \qquad
  \sum_{k} Y_{(ij),(kl)} = Y_{0,(ij)},
\end{equation}
as well as $\tr(R) = \tr(Y) = m + 1$.

Oliveira, Wolkowicz, and Xu \cite{owx} solve \eqref{eq:dnn} by applying ADMM to
the splitting $Y = VRV^T$, alternating the three updates
\begin{align}
  R &\leftarrow \Pspd\!\big(V^T(Y + Z/\beta)V\big), \label{eq:rstep}\\
  Y &\leftarrow \Pi_{\mathcal{Y}}\!\big(VRV^T - (L + Z)/\beta\big), \label{eq:ystep}\\
  Z &\leftarrow Z + \gamma\beta\,(Y - VRV^T), \label{eq:zstep}
\end{align}
where $\Pspd$ denotes Euclidean projection onto the positive semidefinite cone,
$\mathcal{Y} = \{Y \in \Sym^N : Y_{00} = 1,\ \mathcal{G}(Y) = 0,\ 0 \le Y \le 1\}$
is a simple box with fixed zero entries (so $\Pi_{\mathcal{Y}}$ is entrywise
clipping), $\beta > 0$ is the penalty parameter, and
$\gamma \in (0, (1+\sqrt{5})/2)$ is the dual step length.

% =========================================================================
\section{A certified bound}\label{sec:cert0}
% =========================================================================

\subsection{A valid lower bound from any multiplier}\label{sec:cert}

When ADMM is stopped before convergence---as is essential inside branch and
bound---the primal iterate $Y$ does not satisfy $Y = VRV^T$, and the primal
objective $s + \inner{L}{Y}$ may lie above the true optimum. A valid lower
bound must instead be constructed from a dual multiplier $Z \in \Sym^N$.

\begin{lemma}\label{lem:trace}
Every lifted permutation $Y = yy^T$ satisfies $Y = VRV^T$ with
$R = V^TYV \succeq 0$ and $\tr(R) = m + 1$.
\end{lemma}
\begin{proof}
Since $y$ lies in the range of $V$ and $V^TV = I$,
\[
  Y = VV^T Y VV^T = VRV^T, \qquad R = V^T Y V = (V^T y)(V^T y)^T \succeq 0,
\]
and $\tr(R) = \|V^T y\|_2^2 = \|y\|_2^2 = 1 + \sum_{i,j} x_{ij}^2 = m + 1$.
\end{proof}

\begin{proposition}\label{prop:cert}
Let $Z \in \Sym^N$ be any symmetric matrix, let $\lambda \ge \lmax(V^TZV)$, and
let $\mathcal{P} \supseteq \{yy^T : X \in \Pi\}$. Then
\begin{equation}\label{eq:cert}
  \mathrm{QAP}(A,B,C) \;\ge\;
  s + \min_{Y \in \mathcal{P}} \inner{L + Z}{Y} - (m + 1)\lambda .
\end{equation}
\end{proposition}
\begin{proof}
For any lifted permutation $Y = VRV^T$ (Lemma~\ref{lem:trace}), since
$R \succeq 0$ we have
\[
  \inner{Z}{Y} \;=\; \inner{V^T Z V}{R} \;\le\; \lmax(V^T Z V)\,\tr(R)
  \;\le\; (m + 1)\lambda .
\]
Therefore,
\[
  \inner{L}{Y} \;=\; \inner{L + Z}{Y} - \inner{Z}{Y}
  \;\ge\; \inner{L + Z}{Y} - (m + 1)\lambda
  \;\ge\; \min_{Y' \in \mathcal{P}} \inner{L + Z}{Y'} - (m + 1)\lambda . \qedhere
\]
\end{proof}

The trace-penalized dual formula \eqref{eq:cert}, valid at any iterate $Z$ via
the redundant trace constraint $\tr(R) = m + 1$, is established in Graham et
al.\ \cite{graham} (strengthening the bound of \cite{owx}; they evaluate it
over the separable gangster-and-box set $\mathcal{Y}$ every 100 iterations)
and appears in the same form for graph partitioning in de Meijer et al.\
\cite[eq.~(32)]{dmswz} (where the polyhedral minimum is evaluated over a linear
programming relaxation). Proposition~\ref{prop:cert} holds for \emph{every}
symmetric $Z$, regardless of whether the splitting algorithm has converged.
Making \eqref{eq:cert} both tight and inexpensive enough to evaluate every few
iterations inside branch and bound rests on two choices: the multiplier $Z$ and
the polyhedral relaxation $\mathcal{P}$.

\paragraph{The implied $R$-step multiplier.}
To obtain a small $\lambda \ge \lmax(V^TZV)$, Oliveira et al.\ \cite{owx}
project $V^TZV$ explicitly onto the negative semidefinite cone, which requires
an extra eigendecomposition at every check. We avoid this cost by using the
multiplier implied by the $R$-step \eqref{eq:rstep}. Let
$W = V^T(Y + Z/\beta)V$ be the matrix projected in \eqref{eq:rstep}, and define
\begin{equation}\label{eq:zprime}
  Z' \;=\; Z + \beta(Y - VRV^T),
  \qquad\text{so that}\qquad
  V^T Z' V \;=\; \beta\big(W - \Pspd(W)\big) \;\preceq\; 0 .
\end{equation}
In exact arithmetic, $V^T Z' V$ is $\beta$ times the negative semidefinite part
of $W$, so $\lmax(V^T Z' V) \le 0$ by construction. Crucially, this remains
true even when the eigenvectors used to approximate $\Pspd(W)$ are inaccurate:
because $\Pspd(W)$ is formed as $W$ minus its computed negative part
$\sum_{w_k < 0} w_k v_k v_k^T$, the difference $W - \Pspd(W)$ is identically
that negative semidefinite sum. In floating-point arithmetic,
$\lmax(V^T Z' V)$ is at most a tiny positive rounding residual, which we bound
below using Rump's Cholesky criterion and backward-error margins
(Appendix~\ref{sec:fp}).

\paragraph{The polyhedral evaluation.}
Taking $\mathcal{P} = \mathcal{Y}$ in \eqref{eq:cert} gives the separable box
evaluation used in \cite{graham}: for $M = L + Z'$,
$\min_{Y \in \mathcal{Y}} \inner{M}{Y}$ is $M_{00}$ plus the sum of all
negative non-gangster entries of $M$. In an unimplemented remark, Graham et
al.\ \cite{graham} observed that this polyhedral set could be strengthened by
restricting each row and column of $Y$ (ignoring the first) to be a scalar
multiple of a vectorized doubly stochastic matrix. We realize that
strengthening directly---without solving a general linear program---by
exploiting that every permutation is a linear assignment at two levels. Writing
$M_{(ij),\cdot}$ for row $(ij)$ of $M$, any permutation $\sigma$ satisfies
\begin{equation}\label{eq:gl}
  \inner{M}{yy^T} \;=\; M_{00}
  + \sum_{i}\Big( 2M_{0,(i\sigma_i)} + M_{(i\sigma_i),(i\sigma_i)}
    + \sum_{k \ne i} M_{(i\sigma_i),(k\sigma_k)} \Big).
\end{equation}
For fixed $(i, \sigma_i)$, the inner sum is the cost of a perfect matching
between facilities $k \ne i$ and locations $l \ne \sigma_i$, so it is bounded
below by the optimal value $\LAP_{ij}$ of the $(m-1)\times(m-1)$ linear
assignment problem on the submatrix $\{M_{(ij),(kl)} : k \ne i,\ l \ne j\}$.
Consequently,
\begin{equation}\label{eq:glbound}
  \min_{\sigma}\inner{M}{yy^T} \;\ge\; \GL(M) \;:=\; M_{00} + \LAP(c),
  \qquad
  c_{ij} = 2M_{0,(ij)} + M_{(ij),(ij)} + \LAP_{ij},
\end{equation}
which is a Gilmore--Lawler bound \cite{gilmore,lawler} on the lifted matrix
$M$.\footnote{We are aware of the recent preprint of Hou, Nguyen, and Toh
\cite{quads} (November~27, 2026), which also develops a parallel $\DNN$-based
branch-and-bound solver using mixed-precision ADMM, any-iterate
Gilmore--Lawler lower bounds, Cholesky-based numerical safeguards, cutoff- and
forecast-based early stopping, folded-dual parent-to-child warm starts, and
Lagrangian cut strengthening with inheritance. Our work was conducted
independently: the standalone certified $\DNN$ bound was committed to \cognac
on October~28, 2026 (GitHub commit \texttt{a57cc962}) and integrated into
branch and bound two hours later (commit \texttt{f5e5c516}).} Indeed, $\GL(M)$ equals the minimum of $\inner{M}{Y}$ over the
asymmetric polyhedron $\mathcal{P}_{\GL}$ in which each column $(ij)$ of $Y$
(restricted to $k \ne i$, $l \ne j$) is $x_{ij}$ times a doubly stochastic
matrix with $x_{ij} = Y_{0,(ij)}$ doubly stochastic---a relaxation of the
symmetric row-and-column set remarked in \cite{graham}---and therefore bounds
the DNN relaxation \eqref{eq:dnn} itself, not merely permutations (by
\eqref{eq:dnn-id}, every feasible $Y$ of \eqref{eq:dnn} lies in
$\mathcal{P}_{\GL}$, so assignment duality applies at both levels). The bound \eqref{eq:glbound} is never weaker than the box evaluation over $\mathcal{Y}$ and reaches a given
certified value $1.5\times$ to $6\times$ sooner in \texttt{nug20} benchmarks. Moreover,
any valid dual lower bound on $\LAP_{ij}$ may substitute for an exact solve---in
particular, simple row-then-column matrix reduction costs only $O(m^2)$ per
$(i,j)$. Our implementation uses row-then-column reduction for the inner
subproblems during routine checks and switches to exact Hungarian solves
whenever the resulting bound approaches the cutoff.

\begin{remark}
Nothing in the certified lower bound depends on the ADMM having converged, on
the accuracy of its subspace eigenvectors, or on the single-precision
arithmetic used inside the $R$-step (Section~\ref{sec:impl}). Only the
multiplier $Z'$, the Cholesky bound of Appendix~\ref{sec:fp}, and the
two-level assignment bound \eqref{eq:glbound} enter the certificate, all
evaluated in double precision.
\end{remark}

\paragraph{Floating-point safety.}
The certified bound is evaluated in double precision with backward-error
safety margins covering cancellation in $(C, s)$, the upper bound on $\lmax(V^T Z' V)$ via Rump's Cholesky criterion \cite{rump}, and
rounding errors in forming $M = L + Z'$ and evaluating \eqref{eq:glbound}.
Appendix~\ref{sec:fp} records the margin formulas and their caveats; the total
margin scales linearly with problem magnitude (roughly $10^{-7}$ in objective
units on $m = 28$ grid subproblems).

\subsection{Fast ADMM iterations}\label{sec:impl}

Three implementation choices keep the per-iteration cost low; by the remark
above, none of them can compromise the validity of the certified bound.

\paragraph{Implicit $O(m^4)$ products with $V$.}
We choose $V_m$ to be the first $m - 1$ columns of the symmetric Householder
reflector $H \in \R^{m\times m}$ satisfying $H e_{m-1} = e/\sqrt{m}$. Applying
$V^T M V$ and $V R V^T$ then reduces to a Householder reflection along each of
the four tensor modes followed by a $2\times 2$ rotation coupling coordinate
$0$, costing $O(m^4)$ operations rather than the $O(m^6)$ cost of dense
products with an explicit matrix $V$.

\paragraph{Chebyshev-filtered subspace eigensolver.}
The projected matrix $W = V^T(Y + Z/\beta)V$ has order $K = (m-1)^2 + 1$ and
hundreds of eigenvalues of each sign, yet its eigenspaces evolve slowly across
iterations. We track the negative eigenspace by Chebyshev-filtered subspace
iteration in single precision, refreshing with a full eigendecomposition every
20 to 120 iterations. Because the approximate projection $\tilde{R}$ is formed
as $W$ minus the computed negative part, subspace inaccuracy affects only
convergence speed and never the validity of the certificate. Similar polynomial-filtered projections
have recently been explored for GPU-based first-order SDP solvers
\cite{kang,sunkang}.

\paragraph{Scaling and Peaceman--Rachford step.}
Before iterating, the lifted cost is scaled so that $\max_{p,q}|L_{pq}| = 1$.
We employ the Peaceman--Rachford variant of \cite{graham} with dual step
lengths $\gamma_1 = \gamma = 1$ and penalty parameter $\beta = \theta m / 3$
(the values of $\theta$ are given in Section~\ref{sec:results}). The certified
bound is evaluated every 10 iterations.

% =========================================================================
\section{Regional cuts and cutting-plane ADMM}\label{sec:cuts}
% =========================================================================

On structured instances such as \texttt{nug30} or \texttt{wil50}, the optimal DNN matrix $Y$
already nearly satisfies every Boolean-quadric triangle inequality on its own
individual entries: at the root of \texttt{nug30}, the maximum entrywise violation is
only $0.004$, and adding entrywise triangle cuts raised the bounds of two
difficult \texttt{nug30} subproblems by at most $0.2$ and $0.4$ (best gain over
10 Polyak subgradient rounds) against gaps of $76$ and $29$.
On these structured instances, the remaining relaxation gap resides not in
triples of individual assignments, but in \emph{aggregates} of assignments over
subsets of locations.

\subsection{Regional moments and triangle inequalities}

Let $S \subseteq \{0,\dots,m-1\}$ be a subset of locations. For any permutation
matrix $X \in \Pi$, define the binary indicator
\[
  z_i^S \;=\; \sum_{a \in S} x_{ia} \;\in\; \{0, 1\}
\]
that facility $i$ is assigned to a location in $S$. Its first and second
moments are linear functions of the lifted matrix $Y = yy^T$:
\begin{equation}\label{eq:moments}
  p_i^S \;=\; \sum_{a \in S} Y_{(ia),(ia)} \;=\; z_i^S,
  \qquad
  W_{ij}^S \;=\; \sum_{a,b \in S} Y_{(ia),(jb)} \;=\; z_i^S z_j^S
  \qquad (i \ne j).
\end{equation}
For any $Y$ feasible for \eqref{eq:dnn}, we take \eqref{eq:moments} as the
definition of the regional moments $p^S \in \R^m$ and $W^S \in \Sym^m$ (with
diagonal $W_{ii}^S = p_i^S$). Because the $(m+1)\times(m+1)$ matrix
$\begin{pmatrix} 1 & (p^S)^T \\ p^S & W^S \end{pmatrix}$ is a linear
compression of $Y \succeq 0$, it is automatically positive semidefinite for
every feasible $Y$: enforcing positive semidefiniteness on $(p^S, W^S)$ adds
nothing. What the DNN relaxation fails to enforce is that the indicators
$z_i^S$ are binary.

\begin{proposition}\label{prop:tri}
Let $S$ be a set of locations and let $i, j, k$ be distinct facilities. Every
lifted permutation satisfies
\begin{align}
  W_{ij}^S + W_{ik}^S - W_{jk}^S - p_i^S &\le 0, \label{eq:t1}\\
  p_i^S + p_j^S + p_k^S - W_{ij}^S - W_{ik}^S - W_{jk}^S &\le 1, \label{eq:t2}
\end{align}
together with the two inequalities obtained from \eqref{eq:t1} by exchanging
$i$ with $j$ or with $k$.
\end{proposition}
\begin{proof}
For $z = (z_i^S, z_j^S, z_k^S) \in \{0,1\}^3$, the left-hand side of
\eqref{eq:t1} equals
$z_i z_j + z_i z_k - z_j z_k - z_i = -z_i(1-z_j)(1-z_k) - (1-z_i)z_j z_k \le 0$,
and \eqref{eq:t2} is the expansion of
$(1-z_i)(1-z_j)(1-z_k) + z_i z_j z_k \ge 0$.
\end{proof}

Inequalities \eqref{eq:t1}--\eqref{eq:t2} are the triangle inequalities of the
Boolean quadric polytope \cite{padberg} applied to the regional indicator
vector $z^S$. By symmetry, the same construction applies with the roles of
facilities and locations exchanged ($S$ a set of facilities and $i,j,k$
locations), and at any node of a branch-and-bound tree with $S$ restricted to
the free locations. We call \eqref{eq:t1}--\eqref{eq:t2} \emph{regional
triangle inequalities} and $S$ a \emph{region}. For singleton regions
$|S| = 1$, the gangster constraints force $W_{ij}^S = 0$ for distinct
facilities $i \ne j$, so \eqref{eq:t1}--\eqref{eq:t2} collapse to redundant
same-location constraints already implied by \eqref{eq:dnn}; the additional
strength comes from aggregating multiple locations.

The proof also clarifies how \eqref{eq:t1}--\eqref{eq:t2} constrain fractional
relaxation points. Viewing $(p^S, W^S)$ as first and second moments of a
pseudo-distribution over facility placements, the slack
$1 - p_i^S - p_j^S - p_k^S + W_{ij}^S + W_{ik}^S + W_{jk}^S$ of \eqref{eq:t2}
is the pseudo-probability that $i, j, k$ lie all inside $S$ or all outside $S$,
while the slack of \eqref{eq:t1} is the pseudo-probability that $i$ lies on one
side of $S$ and $j, k$ lie on the other. The regional triangle inequalities
require these four event weights to be nonnegative.

\subsection{Strict separation from the DNN relaxation}

\begin{proposition}\label{prop:strict}
There exists a QAP with nonnegative data for which the DNN relaxation
\eqref{eq:dnn} has optimal value $9$, the integer optimum is $10$, and
\eqref{eq:dnn} augmented with a single regional triangle inequality
\eqref{eq:t2} has optimal value $10$.
\end{proposition}
\begin{proof}
Take $n = 6$ with $C = 0$ and $s = 0$, partition the facilities into two groups
of three and the locations into two groups of three, and let $A = B$ be the
adjacency matrix of $K_{3,3}$ (entries $1$ across groups and $0$ within
groups). Let $F$ be the first three facilities and $S$ the first three
locations. For any permutation placing $t \in \{0,1,2,3\}$ facilities of $F$
into $S$, the objective is $2(t^2 + (3-t)^2) = 9 + 4(t - \tfrac{3}{2})^2$,
whose minimum over integers is $10$.

For any $Y$ feasible for \eqref{eq:dnn}, define $t = \sum_{i\in F} p_i^S$ and
$u = \sum_{i<j,\,i,j\in F} W_{ij}^S$. By the assignment identities
\eqref{eq:dnn-id}, every DNN-feasible $Y$ satisfies
$\sum_{i=1}^6 p_i^S = 3$, $\sum_{j=1}^6 W_{ij}^S = 3p_i^S$, and
$W_{ii}^S = p_i^S$, whence
$\sum_{i\in F,\,k\notin F} W_{ik}^S = 2t - 2u$ and the lifted objective is
\[
  \inner{L}{Y} \;=\; 2 \sum_{i\in F,\,k\notin F} (p_i^S + p_k^S - 2W_{ik}^S)
  \;=\; 18 - 8t + 8u \;=\; 10 + 8g(Y),
\]
where $g(Y) = 1 - t + u$ is the slack of \eqref{eq:t2} on $F$ and $S$.
Imposing $g(Y) \ge 0$ therefore lifts the relaxation lower bound to $10$,
attained by any integer optimum. Moreover, positive semidefiniteness of the
compressed regional moment matrix implies that the quadratic form for
$(\sum_{i\in F} z_i^S - \tfrac{3}{2})^2$ has nonnegative moment value
$2u - 2t + \tfrac{9}{4} \ge 0$, so
$\inner{L}{Y} = 9 + 4(2u - 2t + \tfrac{9}{4}) \ge 9$ on all of \eqref{eq:dnn}.

To see that the plain DNN optimum attains $9$, define $Q \in \Sym^6$ with unit
diagonal, $-\tfrac{1}{2}$ between distinct facilities of the same group, and
$0$ across groups; set $p_i = \tfrac{1}{2}$ and $W = \tfrac{1}{4}(ee^T + Q)$.
Define $Y \in \Sym^{37}$ by $Y_{00} = 1$,
$Y_{0,(ia)} = Y_{(ia),(ia)} = \tfrac{1}{6}$, zero on the gangster entries, and
for $i \ne j$, $a \ne b$,
\[
  Y_{(ia),(jb)} \;=\; \begin{cases}
    W_{ij}/6, & a, b \text{ in the same group of locations},\\
    (\tfrac{1}{2} - W_{ij})/9, & \text{otherwise}.
  \end{cases}
\]
This $Y$ is feasible for \eqref{eq:dnn} (its eigenvalues are $2$,
$\tfrac{1}{4}$ with multiplicity $8$, $\tfrac{3}{16}$ with multiplicity $16$,
and $0$ with multiplicity $12$), satisfies every entrywise triangle inequality
on $Y$ with slack at least $\tfrac{1}{12}$, violates \eqref{eq:t2} on $F$ and
$S$ by $g(Y) = -\tfrac{1}{8}$, and achieves $\inner{L}{Y} = 9$. Every step
above is verified in exact rational arithmetic by the accompanying script
\texttt{k33\_check.py}.
\end{proof}

Proposition~\ref{prop:strict} exhibits the exact mechanism: the DNN relaxation
can place a fractional count ($\tfrac{3}{2}$ facilities of a group) inside $S$
with zero variance. The regional triangle inequalities forbid concentrating a
fractional count with small variance.

\subsection{Choosing the regions}\label{sec:regions}

Although Proposition~\ref{prop:tri} is valid for arbitrary $S$, its strength
depends on aligning the region family $\mathcal{S}$ with the distance matrix
$B$.

\paragraph{Grid problems.}
For the \texttt{nug}, \texttt{sko}, \texttt{tho}, and \texttt{wil} families of QAPLIB, $B$ is the Manhattan
distance matrix of an $r \times c$ rectangular grid. Let $\mathcal{S}$ consist
of the $r - 1$ row prefixes $\{a : \mathrm{row}(a) < t\}$ and the $c - 1$
column prefixes $\{a : \mathrm{col}(a) < t\}$. Then $B$ decomposes exactly as a
sum of cut semimetrics,
\begin{equation}\label{eq:decomp}
  b_{ab} \;=\; \sum_{S \in \mathcal{S}} \big|\mathbf{1}_{a\in S} - \mathbf{1}_{b\in S}\big|,
  \qquad\text{so}\qquad
  \sum_{i,j} a_{ij}\,b_{\pi(i)\pi(j)}
  \;=\; \sum_{S \in \mathcal{S}} \sum_{i,j} a_{ij}\big(z_i^S + z_j^S - 2z_i^S z_j^S\big).
\end{equation}
The QAP objective is therefore a sum over the $r + c - 2$ regions of the flow
cut across each prefix---a stack of graph-partition problems with fixed part
sizes, coupled by the requirement that a single permutation induce all
partitions. The regional moments \eqref{eq:moments} are precisely the variables
of these coupled partition problems, and \eqref{eq:t1}--\eqref{eq:t2} are the
exact triangle inequalities known to strengthen SDP relaxations of graph
partitioning \cite{dmswz}. On \texttt{wil50} ($5 \times 10$), there are only $13$
regions and $13 \cdot 4\binom{50}{3} \approx 10^6$ inequalities at the root,
small enough to separate by direct enumeration.

\paragraph{Clustered distances.}
In Taillard's \texttt{tai}$n$\texttt{b} problems \cite{taillard}, the entries of $B$ are rounded
Euclidean distances among points in the plane grouped into a few tight,
well-separated clusters, so that 92\% to 98\% of total distance occurs between
clusters; on \texttt{tai20b}, \texttt{tai25b}, \texttt{tai30b}, and \texttt{tai50b} the clusters are moreover
nearly collinear.
A one-dimensional metric decomposes into prefix cut semimetrics exactly as in
\eqref{eq:decomp}, and a planar Euclidean metric decomposes approximately into
half-planes. We therefore construct $\mathcal{S}$ automatically from $B$ as the
union of three sets: (i) the $n - 1$ prefixes along the first principal axis of
a two-dimensional classical scaling of $B$; (ii) the $K$ top clusters of an
average-linkage dendrogram of $B$ (where $K$ is chosen at the largest jump in
merge height) together with all their unions; and (iii) in four planar
directions, the half-plane prefixes whose gap to the next location is at least
$3\%$ of the diameter. This yields 27, 32, 42, 48, 61, and 86 regions for
\texttt{tai25b} through \texttt{tai60b}. By contrast, regions constructed on the facility side
from the flow matrix $A$, as well as random regions, produced no improvement on
these instances.

\paragraph{Related work.}
Mittelmann and Peng \cite{mp} exploit Manhattan and Hamming distance structure
through a different property---positive semidefiniteness of
$\alpha ee^T - XBX^T$---to build compact SDP relaxations; that constraint is
already implied by \eqref{eq:dnn}, so their bounds lie below DNN (46,526 on
\texttt{wil50}). Box inequalities for the QAP polytope \cite{jk} take the form
$(q - r)(q - r - 1) \ge 0$ for integer counts $q$ of assignments and integers
$r$; the three-facility all-positive regional triangle inequality \eqref{eq:t2}
is precisely the count inequality $(q - 1)(q - 2) \ge 0$ for
$q = z_i^S + z_j^S + z_k^S$ divided by two, and we evaluate larger members of
that family in Section~\ref{sec:other}. De Meijer et al.\ \cite{dmswz} enforce
triangle inequalities inside a cutting-plane ADMM for graph partitioning;
compressing \eqref{eq:dnn} to a single region $S$ yields a graph-partitioning
relaxation with prescribed part sizes $|S|$ and $m - |S|$. To our knowledge,
regional triangle inequalities derived from cut-semimetric decompositions of
the distance matrix have not previously been applied to the QAP.

\subsection{Extending the certificate to cuts}\label{sec:certcuts}

For a fixed region family $\mathcal{S}$, define the extended relaxation optimum
\begin{equation}\label{eq:dnnp-def}
  \DNNp(\mathcal{S}) \;=\; s + \min\big\{\inner{L}{Y} : Y \text{ satisfies }
  \eqref{eq:dnn} \text{ and } \eqref{eq:t1}\text{--}\eqref{eq:t2}
  \text{ for all } S \in \mathcal{S}\big\}.
\end{equation}
In practice, our algorithm maintains an active subset of regional inequalities
$\inner{G_t}{Y} \le h_t$ for $t = 1, \dots, T$, where each $G_t \in \Sym^N$ is
sparse and $h_t \in \{0, 1\}$, and computes a finite-budget lower bound
$\ell_k \le \DNNp(\mathcal{S}) \le \mathrm{QAP}(A,B,C)$ at check iteration $k$.

\begin{proposition}\label{prop:certcuts}
For any $Z \in \Sym^N$, $\lambda \ge \lmax(V^T Z V)$, and $\mu \in \R^T$ with
$\mu \ge 0$,
\begin{equation}\label{eq:certcuts}
  \mathrm{QAP}(A,B,C) \;\ge\;
  s + \GL\!\Big(L + \sum_{t=1}^T \mu_t G_t + Z\Big)
  - \sum_{t=1}^T \mu_t h_t - (m + 1)\lambda .
\end{equation}
\end{proposition}
\begin{proof}
For every lifted permutation $Y = yy^T$, Proposition~\ref{prop:tri} and
$\mu \ge 0$ imply
$\inner{L}{Y} \ge \inner{L + \sum_{t=1}^T \mu_t G_t}{Y} - \sum_{t=1}^T \mu_t h_t$.
Applying Proposition~\ref{prop:cert} and \eqref{eq:glbound} to the modified
lifted cost $L + \sum_{t=1}^T \mu_t G_t$ yields \eqref{eq:certcuts}.
\end{proof}

Thus the certified bound with cuts is simply the certified bound of
Section~\ref{sec:cert0} evaluated on a modified cost matrix, minus a scalar
shift. The floating-point safety margins of Appendix~\ref{sec:fp} extend
directly by incorporating the magnitudes of the added cut terms and rounding
$\sum_t \mu_t h_t$ upward.

\subsection{Cutting-plane ADMM in moment space}\label{sec:cpadmm}

A naive way to optimize \eqref{eq:certcuts} is an outer subgradient loop: solve
\eqref{eq:dnn} for fixed cost $L + \sum_t \mu_t G_t$, separate violated cuts at
the final $Y$, take a subgradient step in $\mu$, and repeat. That approach
requires many rounds of several hundred iterations each. Following de Meijer
et al.\ \cite{dmswz}, imposing the inequalities directly inside the polyhedral
ADMM step \eqref{eq:ystep} reaches a given bound roughly five times faster,
replacing the box projection of $U = VRV^T - (L + Z)/\beta$ onto $\mathcal{Y}$
by an approximate projection onto
\[
  \mathcal{Y} \cap \big\{Y \in \Sym^N : \inner{G_t}{Y} \le h_t,\ t = 1,\dots,T\big\}
\]
via Dykstra's algorithm \cite{dykstra}, cycling over $\mathcal{Y}$ and the $T$
half-spaces. Dykstra's correction for half-space $t$ is a nonnegative multiple
$\nu_t G_t$ ($\nu_t \ge 0$) updated by Hildreth's step:
\begin{equation}\label{eq:hildreth}
  \nu_t' \;=\; \max\!\Big(0,\ \nu_t + \frac{\inner{G_t}{Y} - h_t}{\|G_t\|_F^2}\Big),
  \qquad
  Y \;\leftarrow\; Y - (\nu_t' - \nu_t)\,G_t .
\end{equation}
Maintaining Dykstra's invariant $U = Y + Q_{\mathcal{Y}} + \sum_{t=1}^T \nu_t G_t$
(where $Q_{\mathcal{Y}}$ is the box correction), the box projection step
reduces to $Y = \Pi_{\mathcal{Y}}\!\big(U - \sum_{t=1}^T \nu_t G_t\big)$
without storing $Q_{\mathcal{Y}}$ explicitly. The entire projection state
therefore reduces to the vector $\nu \in \R^T_+$, which is carried forward from
one ADMM iteration to the next. By default we perform one sweep per ADMM
iteration (and three sweeps on \texttt{wil50}).

\begin{figure}[t]
\centering
\begin{tikzpicture}
\node[
  draw=vizBorder, line width=0.75pt,
  rounded corners=6pt,
  fill=vizSurface,
  inner xsep=13pt, inner ysep=11pt,
  text=vizInk,
  path picture={
    \fill[vizCobalt]
      (path picture bounding box.north west)
      rectangle ([yshift=-2.6pt]path picture bounding box.north east);
  }
] {\begin{minipage}{0.91\textwidth}
\small
{\color{vizNavy}\textbf{Procedure} \textsc{CP-ADMM-Step}}($Y, Z, \nu$, active cuts $\{(G_t, h_t)\}_{t=1}^T$, penalty $\beta$)\par
\vspace{5pt}{\color{vizBorder}\hrule height 0.5pt}\vspace{4pt}
\begin{enumerate}\setlength{\itemsep}{3pt}\renewcommand{\labelenumi}{\textcolor{vizCobalt}{\textbf{\arabic{enumi}.}}}
\item \emph{Semidefinite step ($R$-step):} Form $W = V^T(Y + Z/\beta)V$ in $O(m^4)$ via Householder transforms; compute approximate projection $\tilde{R} = W - W_-$ via single-precision Chebyshev-filtered subspace iteration (with periodic full refresh) and set $R \leftarrow \tilde{R}$.
\item \emph{First dual update (Peaceman--Rachford):} Set $Z' = Z + \beta(Y - VRV^T)$ and update $Z \leftarrow Z'$.
\item \emph{Polyhedral and cut projection ($Y$-step):} Form $U = VRV^T - (L + Z)/\beta$, clip $Y \leftarrow \Pi_{\mathcal{Y}}(U - \sum_{t=1}^T \nu_t G_t)$, accumulate regional moments $(p^S, W^S)$ via \eqref{eq:moments}, and run Dykstra sweep(s) \eqref{eq:hildreth} on the regional moment matrices to update $\nu \ge 0$; reconstruct $Y \leftarrow \Pi_{\mathcal{Y}}(U - \sum_{t=1}^T \nu_t G_t)$.
\item \emph{Second dual update:} Update $Z \leftarrow Z + \beta(Y - VRV^T)$.
\item \emph{Certification (every 10 iterations):} Using $\mu = \beta\nu \ge 0$ (rescaled by $\max|L|$) and $Z'$ from step~2, evaluate \eqref{eq:certcuts} in double precision with the Rump Cholesky bound and rounding margins of Appendix~\ref{sec:fp}.
\item \emph{Separation (every 100 iterations):} Recompute $(p^S, W^S)$ on the current $Y$, enumerate regional triples, and append up to 1,000 newly violated inequalities (violation $> 10^{-4}$) with $\nu_t = 0$.
\end{enumerate}
\end{minipage}};
\end{tikzpicture}
\caption{One iteration of certified cutting-plane ADMM for $\DNNp$.}\label{fig:cpadmm}
\end{figure}

\paragraph{Moment-space complexity.}
Each regional inequality \eqref{eq:t1}--\eqref{eq:t2} depends only on the
moments $(p^S, W^S)$ of its region $S$, and moving along $G_t$ shifts the
moments of any other region $S'$ by multiples depending solely on the overlap
cardinality $|S \cap S'|$. The Hildreth updates \eqref{eq:hildreth} can
therefore execute entirely on the small regional moment matrices---roughly $80$
floating-point operations per inequality---touching the full matrix $Y$ only
once per sweep to form $U - \sum_t \nu_t G_t$, clip onto $\mathcal{Y}$, and
accumulate the moments. With $13{,}000$ active inequalities on a \texttt{wil50}
subproblem ($m = 47$), the cut projection adds only 4\% to 13\% to the time per
iteration, depending on certificate frequency.

\paragraph{Certification and separation.}
From the optimality conditions of the projection, the scaled Dykstra variables
$\mu = \beta\nu$ (multiplied by $\max|L|$ in original objective units) serve as
dual multipliers satisfying $\mu \ge 0$ by construction. At every check,
\eqref{eq:certcuts} is evaluated using this $\mu$ and the $R$-step multiplier
$Z'$ of \eqref{eq:zprime}; again, validity does not require Dykstra's algorithm
or ADMM to have converged (Figure~\ref{fig:cpadmm}). Every 100 iterations, we
enumerate all regional triples on the current projected $Y$ and append the
$1{,}000$ most violated inequalities (violation exceeding $10^{-4}$) not already
in the pool, initializing $\nu_t = 0$. No inequalities are dropped in the root
runs below; at most $61{,}000$ are added over $6{,}000$ iterations, of which
$800$ to $8{,}700$ carry positive multipliers at termination. On three depth-3
subproblems of \texttt{wil50} with an identical pool of $13{,}000$ inequalities,
cutting-plane ADMM reached a target certified bound $4.7\times$, $5.7\times$,
and $4.8\times$ fewer iterations than outer subgradient rounds ($1{,}040$
against $4{,}860$ iterations on the first) and continued to a higher bound.

\subsection{Higher-order and swap-optimality inequalities}\label{sec:other}

The regional triangle inequalities are the smallest members of broader valid
families on the same moments $(p^S, W^S)$: general count inequalities
$(q - r)(q - r - 1) \ge 0$ for $q = \sum_{i\in T} z_i^S$ and integers $r$
(yielding the pentagonal inequalities of \cite{padberg} for $|T| = 5$ and the
box inequalities of \cite{jk} for general $T$), as well as all valid inequalities
on seven indicators separated by projection onto the convex hull of feasible
$\{0,1\}^7$ configurations. We implemented and tested each of these families
and found none competitive once regional triangles were present: on a \texttt{tho40}
subproblem, 200 box inequalities added $30$ on top of a $2{,}200$ gain from
triangles, and five-point and seven-point families trailed triangles alone at
equal iteration budgets on both \texttt{tho40} and \texttt{wil50}. We also tested linear
inequalities valid for 2-optimal permutations (those unimproved by any pairwise
swap). Although strong as linear inequalities, the DNN relaxation captured only
about a tenth of their nominal strength---gaining roughly $1.4$ on a \texttt{wil50}
subproblem and $70$ to $290$ per round on \texttt{tho40} subproblems whose gaps to the
cutoff are much larger.

% =========================================================================
\section{Use in branch and bound}\label{sec:bnb}
% =========================================================================

Inside branch and bound, a relaxation is judged by more than its root value. At
each node we seek to determine as cheaply as possible whether the bound exceeds
the incumbent less a fathoming tolerance (the \emph{cutoff} $\tau$), and when
it does not, to pass as much computed state as possible to the node's children.
We summarize the mechanisms of $\DNNp$ that enable efficient search; their
integration with $\QPB$, branching rules, and parallel execution is treated in
the companion paper \cite{companion}. The certified $\DNN$ bound was first
integrated into \cognac's branch-and-bound search on October~28, 2026 (commits
\texttt{a57cc962} and \texttt{f5e5c516}), yielding a full certified proof of
\texttt{nug30} on October~29 (commit \texttt{f8107dd5}); regional triangle
inequalities were added on October~31 (commit \texttt{5e59c70c}).

\paragraph{Early stopping at the cutoff and giving up.}
Because \eqref{eq:cert} and \eqref{eq:certcuts} are certified at every check,
a solve stops at the first check exceeding $\tau$---typically after a small
fraction of the iterations required for convergence, with no residual tolerance
involved. Conversely, a node whose certified bound, extrapolated generously
from its recent gains, cannot reach $\tau$ is abandoned early and branched on;
giving up affects search time but never validity.

\paragraph{Parent-to-child warm starting.}
Suppose a child subproblem fixes assignment $x_{ij} = 1$, corresponding to
parent lifted index $r = 1 + im + j$, and let $\sigma$ map each free child
assignment index $a \in \{1,\dots,(m-1)^2\}$ to its index in the parent. Rather
than starting cold, the child initializes its dual multiplier $Z^c$ by folding
row and column $r$ into coordinate $0$ (preserving $\inner{Z}{Y}$ identically
on every child permutation), and initializes its primal matrix $Y^c$ via a
conditioning-inspired heuristic from the parent's final $Y$ (since intermediate
ADMM iterates need not be moment matrices of a distribution and third moments
are unavailable):
\begin{align}
  Z^c_{ab} &= Z_{\sigma(a),\sigma(b)}, \qquad
  Z^c_{0a} = Z^c_{a0} = Z_{0,\sigma(a)} + Z_{r,\sigma(a)}, \qquad
  Z^c_{00} = Z_{00} + 2Z_{0r} + Z_{rr}, \label{eq:warmz}\\
  q_a &= \begin{cases}
    \mathrm{clip}_{[0,1]}(Y_{r,\sigma(a)} / Y_{rr}), & Y_{rr} \ge 0.05,\\
    \mathrm{clip}_{[0,1]}(Y_{0,\sigma(a)}), & \text{otherwise},
  \end{cases} \nonumber\\
  Y^c_{00} &= 1, \qquad
  Y^c_{0a} = Y^c_{a0} = Y^c_{aa} = q_a, \qquad
  Y^c_{ab} = \mathrm{clip}_{[0,1]}\!\left(Y_{\sigma(a),\sigma(b)}
    \sqrt{\frac{q_a q_b}{Y_{\sigma(a),\sigma(a)}Y_{\sigma(b),\sigma(b)}}}\right)
  \quad (a \ne b), \label{eq:warmy}
\end{align}
with $Y^c_{ab} = 0$ whenever the denominator falls below $10^{-12}$, and with
all child gangster entries remaining zero (inherited from the parent and
reimposed at the child's first $Y$-step). Writing \eqref{eq:warmz} as
$Z^c = T^T Z T$ (where $T$ copies coordinate $0$ into parent coordinate $r$),
multipliers are kept in common objective units across nodes: when parent and
child lifted objectives are normalized by $\alpha_p = \max(1,\max|L_p|)$ and
$\alpha_c = \max(1,\max|L_c|)$, the scaled child multiplier is initialized as
$Z^c_{\mathrm{scaled}} = (\alpha_p/\alpha_c)\,T^T Z^p_{\mathrm{scaled}} T$
(with $\alpha_p$ stored alongside the warm state), independent of $\beta$.
Because the certificate is valid from any starting iterate, warm-start states
are stored compactly as single-precision upper triangles of $(Z, Y)$ together
with $\alpha_p$, so children may be solved on other processes or machines. As
reported in the left half of Table~\ref{tab:warm} for a measured sample of four
parent nodes (one per problem), warm starting from $Z^c$ combined with a
reduced ADMM penalty ($0.36\beta$ for \texttt{nug30} and \texttt{tho40},
$0.25\beta$ for \texttt{wil50}) reduces iterations to fathom by factors of
$3.7\times$ to $5.3\times$, and adding the heuristic $Y^c$ yields a further
3\% to 20\% reduction, with no change in which children fathom.

\paragraph{Cut-pool inheritance and two-phase bounding.}
Because Proposition~\ref{prop:tri} holds for any region and any triple of free
facilities, every active inequality in a parent's pool remains valid at a child
provided none of its three facilities is the newly fixed facility $i$, with its
region $S$ simply restricted to the child's free locations and right-hand side
$h_t$ unchanged. Each child therefore inherits its parent's active cuts and
multipliers $\mu_t = \alpha_p \beta_p \nu^p_t > 0$ (stored in original
objective units) alongside $(Z^c, Y^c)$, initializing its Dykstra dual
variables to $\nu^c_t = \mu_t / (\alpha_c \beta_c)$ at the first $Y$-step (and
rescaling $\nu$ by $\beta_{\mathrm{old}}/\beta_{\mathrm{new}}$ whenever $\beta$
changes): even an unfathomed parent strengthens its children. In the right half
of Table~\ref{tab:warm}, measuring child-side marginal cost after an unfathomed
parent completes a 2,000-iteration cutting-plane phase and the children run
\emph{without} separating new cuts of their own, inheriting the pool raises
child fathoms from 95 to 127 out of 136 across the four sampled parent nodes
(and from 17 to 31 of 35 depth-1 children on \texttt{tai35b}) while roughly
halving total child iterations (excluding the parent's cut phase). In a full
search, each node runs a fast first phase without new cut separation (under the
inherited pool, if any), entering a cutting-plane phase only if it fails to
fathom and finishes within a specified gap \emph{zone} of $\tau$; the zone,
handover rules, and penalty schedules are detailed in \cite{companion}.

\begin{table}[t]\centering
\caption{Effect of warm starts (with reduced penalty) and inherited cut pools
on the children of a measured sample of four parent nodes (one per problem).
Left: no cuts anywhere; ADMM iterations summed over the children fathomed by
all three starts (warm starts run at $0.36\beta$ on \texttt{nug30} and
\texttt{tho40}, $0.25\beta$ on \texttt{wil50}). Right: child-side marginal
outcomes (excluding the parent's 2,000-iteration cutting-plane phase) when
children start from $(Z^c, Y^c)$ without versus with the inherited pool (no new
cut separation at the children); children fathomed and iterations summed over
all children. Every solve uses the same give-up rule.}\label{tab:warm}
\small\setlength{\tabcolsep}{4pt}
\begin{tabular}{lrr@{\quad}rrrr@{\quad}rrrr}
\toprule
 & & & & \multicolumn{3}{c}{Iterations to fathom} & \multicolumn{2}{c}{Fathomed} & \multicolumn{2}{c}{Total iterations}\\
Problem & Depth & Children & Fath.\ & Cold & $Z^c$ & $Z^c,Y^c$ & No pool & Pool & No pool & Pool\\
\midrule
\texttt{nug30} & 1 & 17 & 12 & 1,462 & 276 & 268 & 12 & 14 & 1,428 & 1,142\\
\texttt{tho40} & 3 & 37 & 25 & 4,344 & 1,184 & 1,084 & 25 & 36 & 3,514 & 1,427\\
\texttt{wil50} & 3 & 47 & 41 & 11,280 & 2,921 & 2,432 & 41 & 46 & 4,232 & 2,188\\
\texttt{tai35b} & 0 & 35 & -- & -- & -- & -- & 17 & 31 & 2,835 & 1,324\\
\bottomrule
\end{tabular}
\end{table}

\paragraph{Impact on branch-and-bound trees.}
Tables~\ref{tab:trees} and~\ref{tab:ab} illustrate the search-tree impact of
regional cuts. Table~\ref{tab:trees} places our $\DNNp$ searches (with cluster
regions, starting from $\mathrm{OPT} + 1$) on \texttt{tai35b} and
\texttt{tai40b} alongside the plain-DNN branch-and-bound runs of Fujii et al.\
\cite[Table~4]{fujii}: the observed searches visit $2{,}840\times$ and
$380\times$ fewer nodes, though this is a historical cross-solver comparison
with different branching rules, incumbents, symmetry handling, and hardware;
Table~\ref{tab:ab} provides a controlled attribution within our own solver.
Holding hardware and branching rules fixed and switching only the cutting-plane
phase on, $\DNNp$ cuts nodes on the full \texttt{nug30} search by $2.8\times$
and CPU time nearly in half, while on a depth-2 subtree of \texttt{tho40} it
cuts nodes by $17\times$ and CPU time by $3.2\times$; combining the cut phase
with the full handover policy of \cite{companion} (final row) yields a combined
reduction of $26\times$ in nodes and $8.1\times$ in CPU time.

\begin{table}[t]\centering
\caption{Branch-and-bound trees for \texttt{tai35b} and \texttt{tai40b} using $\DNNp$ at every
node (starting from $\mathrm{OPT}+1$), alongside the plain-DNN searches of
\cite[Table~4]{fujii}.}\label{tab:trees}
\small
\begin{tabular}{lrrrr}
\toprule
 & \multicolumn{2}{c}{$\DNNp$} & \multicolumn{2}{c}{Fujii et al.\ \cite{fujii}}\\
Problem & Nodes & CPU hours & Nodes & Core hours\\
\midrule
\texttt{tai35b} & 922 & 1.5 & 2,620,547 & $1.2\times 10^5$\\
\texttt{tai40b} & 733 & 1.4 & 278,465 & $5.0\times 10^4$\\
\bottomrule
\end{tabular}
\end{table}

\begin{table}[t]\centering
\caption{Effect of enabling the cutting-plane phase on branch-and-bound trees,
holding hardware and branching rules fixed. \texttt{nug30}: complete search from the
optimal value as incumbent (4-core Xeon; with the tuned branching and give-up
rules of \cite{companion}, \cognac solves \texttt{nug30} in 856 nodes and
587~CPU~s on an Apple M2~Pro). \texttt{tho40}: complete subtree below one
depth-2 node (Apple M2~Pro); the final row shows the combined effect of the cut
phase and the handover policy of \cite{companion}.}\label{tab:ab}
\small
\begin{tabular}{llrr}
\toprule
Tree & Bound policy & Nodes & CPU s\\
\midrule
\texttt{nug30} & $\DNN$ & 3,688 & 3,030\\
 & $\DNNp$ & 1,302 & 1,667\\
\midrule
\texttt{tho40}, subtree & $\DNN$ & 22,895 & 31,594\\
 & $\DNNp$, zone 0.06 & 1,312 & 9,796\\
 & $\DNNp$, zone 0.06 and policy of \cite{companion} & 877 & 3,894\\
\bottomrule
\end{tabular}
\end{table}

% =========================================================================
\section{Computational results}\label{sec:results}
% =========================================================================

All root bounds in this section were computed from a cold start on one core of
an Apple M2~Pro laptop using Apple Accelerate BLAS (compiled with Apple
\texttt{clang} 17.0.0 under macOS 26.7.1, with the machine otherwise idle).
The $\DNN$ column reports the certified bound after $4{,}000$ ADMM iterations.
The $\DNNp$ column reports the certified bound after an initial uncut solve of
110 to 470 iterations followed by $6{,}000$ cutting-plane iterations adding up
to $1{,}000$ newly violated inequalities every 100 iterations. Regions are the
row and column grid prefixes for \texttt{nug30}, \texttt{sko42}, \texttt{sko49}, \texttt{tho40}, and \texttt{wil50}, and
the cluster regions of Section~\ref{sec:regions} for the \texttt{tai}$n$\texttt{b} problems. The
base penalty parameter $\theta$ (with $\beta = \theta m/3$ at root size
$m = n$) is $0.21$ for \texttt{nug30}, \texttt{tho40}, and \texttt{tai}$n$\texttt{b} and $0.30$ for \texttt{sko42}, \texttt{sko49},
and \texttt{wil50}; the cutting-plane phase multiplies $\beta$ by $2.88$ for \texttt{tho40} and
\texttt{tai}$n$\texttt{b}, $1.40$ for \texttt{sko42} and \texttt{sko49}, $0.70$ for \texttt{wil50}, and $0.36$ for \texttt{nug30}.
Three Dykstra sweeps per iteration are used on \texttt{wil50} and one sweep elsewhere.
These are the branch-and-bound settings of \cite{companion} rather than values
tuned specifically for the root.

\subsection{Certified DNN bounds on small and medium QAPLIB problems}

Table~\ref{tab:bounds} reports root bounds on the 42 QAPLIB instances of
\cite[Table~1]{ab01}, placing our certified $\DNN$ bound (without cuts,
$4{,}000$ ADMM iterations, uniform $\theta = 0.21$) alongside the optimal value
and the classical lower bounds $\GL$, PB, $\QPB$, and SDPB1 reported in
\cite{ab01,zkrw} ($\QPB$ includes one dual-improvement step; all values are
rounded up to the next integer since problem data are integral).

\begin{table}[p]\centering
\caption{Root lower bounds on the 42 QAPLIB instances of \cite[Table~1]{ab01}.
$\GL$, PB, $\QPB$, and SDPB1 are from \cite{ab01,zkrw}; $\DNN$ is the certified
bound of Section~\ref{sec:cert0} after 4,000 ADMM iterations (rounded up).}\label{tab:bounds}
\small
\begin{tabular}{lrrrrrr}
\toprule
Problem & OPT & $\GL$ & PB & $\QPB$ & SDPB1 & $\DNN$\\
\midrule
\texttt{esc16a} & 68 & 38 & 47 & 55 & 47 & 63\\
\texttt{esc16b} & 292 & 220 & 250 & 250 & 250 & 290\\
\texttt{esc16c} & 160 & 83 & 95 & 95 & 95 & 153\\
\texttt{esc16d} & 16 & 3 & $-$19 & $-$19 & $-$19 & 13\\
\texttt{esc16e} & 28 & 12 & 6 & 6 & 6 & 26\\
\texttt{esc16g} & 26 & 12 & 9 & 9 & 9 & 25\\
\texttt{esc16h} & 996 & 625 & 708 & 708 & 708 & 971\\
\texttt{esc16i} & 14 & 0 & $-$25 & $-$25 & $-$25 & 11\\
\texttt{esc16j} & 8 & 1 & $-$6 & $-$6 & $-$6 & 8\\
\midrule
\texttt{had12} & 1652 & 1536 & 1573 & 1592 & 1604 & 1652\\
\texttt{had14} & 2724 & 2492 & 2609 & 2630 & 2651 & 2724\\
\texttt{had16} & 3720 & 3358 & 3560 & 3595 & 3612 & 3720\\
\texttt{had18} & 5358 & 4776 & 5104 & 5143 & 5174 & 5358\\
\texttt{had20} & 6922 & 6166 & 6625 & 6677 & 6713 & 6922\\
\midrule
\texttt{kra30a} & 88900 & 68360 & 63717 & 68572 & 69736 & 86837\\
\texttt{kra30b} & 91420 & 69065 & 63818 & 69021 & 70324 & 87857\\
\midrule
\texttt{nug12} & 578 & 493 & 472 & 482 & 486 & 568\\
\texttt{nug14} & 1014 & 852 & 871 & 891 & 903 & 1011\\
\texttt{nug15} & 1150 & 963 & 973 & 996 & 1009 & 1141\\
\texttt{nug16a} & 1610 & 1314 & 1403 & 1448 & 1461 & 1600\\
\texttt{nug16b} & 1240 & 1022 & 1046 & 1071 & 1082 & 1219\\
\texttt{nug17} & 1732 & 1388 & 1487 & 1529 & 1548 & 1708\\
\texttt{nug18} & 1930 & 1554 & 1663 & 1705 & 1723 & 1894\\
\texttt{nug20} & 2570 & 2057 & 2196 & 2254 & 2281 & 2507\\
\texttt{nug21} & 2438 & 1833 & 1979 & 2055 & 2090 & 2382\\
\texttt{nug22} & 3596 & 2483 & 2966 & 3080 & 3140 & 3529\\
\texttt{nug24} & 3488 & 2676 & 2960 & 3028 & 3068 & 3402\\
\texttt{nug25} & 3744 & 2869 & 3190 & 3272 & 3305 & 3626\\
\texttt{nug30} & 6124 & 4539 & 5266 & 5365 & 5413 & 5950\\
\midrule
\texttt{rou12} & 235528 & 202272 & 200024 & 206102 & 208685 & 235528\\
\texttt{rou15} & 354210 & 298548 & 296705 & 303777 & 306833 & 350216\\
\texttt{rou20} & 725520 & 599948 & 597045 & 607822 & 615549 & 695179\\
\midrule
\texttt{scr12} & 31410 & 27858 & 4727 & 8585 & 11117 & 31410\\
\texttt{scr15} & 51140 & 44737 & 10355 & 12479 & 17046 & 51140\\
\texttt{scr20} & 110030 & 86766 & 16113 & 23960 & 28535 & 106802\\
\midrule
\texttt{tai12a} & 224416 & 195918 & 193124 & 199597 & 203595 & 224416\\
\texttt{tai15a} & 388214 & 327501 & 325019 & 330310 & 333437 & 377100\\
\texttt{tai17a} & 491812 & 412722 & 408910 & 416033 & 419619 & 476524\\
\texttt{tai20a} & 703482 & 580674 & 575831 & 585139 & 591994 & 671674\\
\texttt{tai25a} & 1167256 & 962417 & 956657 & 983456 & 974004 & 1096653\\
\texttt{tai30a} & 1818146 & 1504688 & 1500407 & 1518059 & 1529135 & 1706864\\
\midrule
\texttt{tho30} & 149936 & 90578 & 119254 & 124684 & 125972 & 143575\\
\bottomrule
\end{tabular}
\end{table}

Across all 42 problems, the certified $\DNN$ bound closes on average 88\% of
the gap between $\QPB$ and the optimum (and at least 62\% on every instance),
matching the exact optimum at the root on ten instances. Adding the row and
column prefixes of the $3 \times 10$ grid as regions lifts \texttt{tho30} further from
143,575 to 146,124, closing 40\% of the remaining $\DNN$ gap.

\subsection{Large grid and clustered problems}

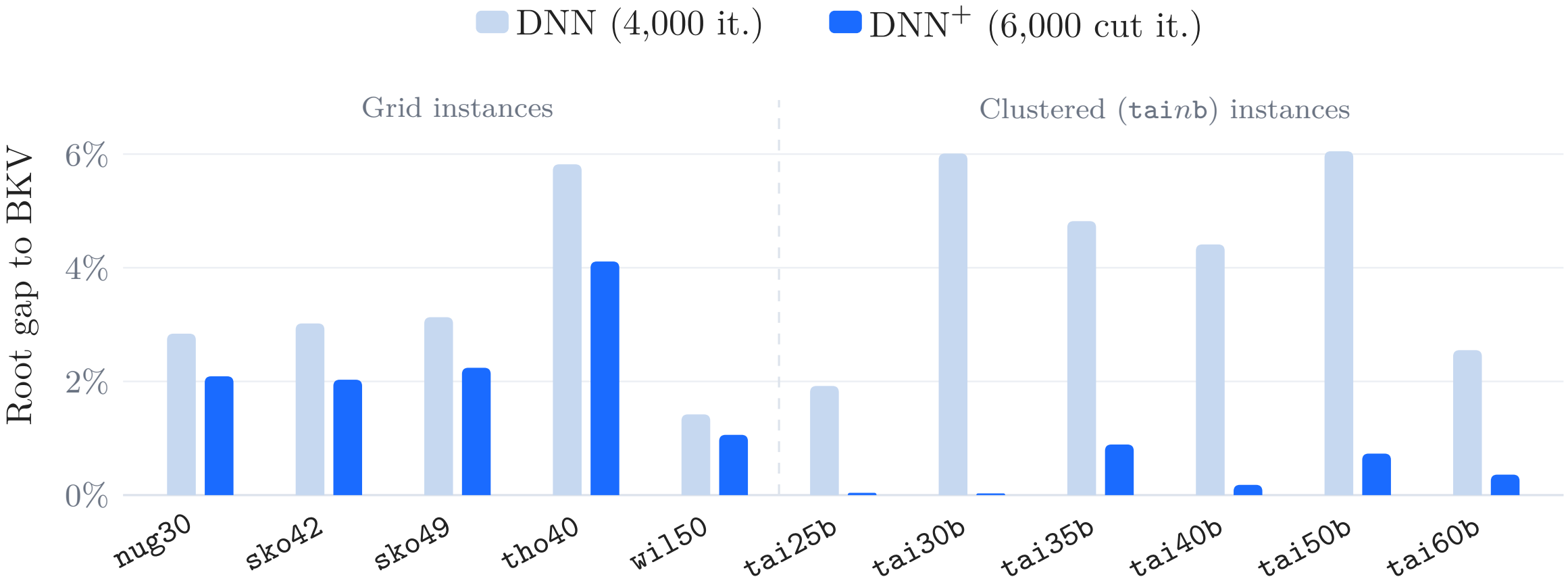
\begin{figure}[t]\centering
\begin{tikzpicture}
\begin{axis}[
  dls axis,
  width=0.95\textwidth,
  height=5.7cm,
  ybar=2.5pt,
  bar width=8pt,
  ymin=0, ymax=7.4,
  ytick={0,2,4,6},
  yticklabel={\pgfmathprintnumber{\tick}\%},
  ylabel={Root gap to BKV},
  symbolic x coords={nug30,sko42,sko49,tho40,wil50,tai25b,tai30b,tai35b,tai40b,tai50b,tai60b},
  xtick=data,
  x tick label style={font=\footnotesize\ttfamily, text=vizInk, rotate=28, anchor=east, yshift=-2pt},
  legend style={
    at={(0.5,1.04)}, anchor=south,
    legend columns=2,
    /tikz/every even column/.append style={column sep=16pt},
    font=\small, text=vizInk, draw=none, fill=none,
  },
  legend image code/.code={
    \draw[draw=none, rounded corners=1.5pt] (0cm,-0.09cm) rectangle (0.32cm,0.13cm);
  },
  enlarge x limits=0.06,
]
% Subtle divider between Grid and Clustered families
\draw[vizBorder, line width=0.6pt, dashed]
  (axis cs:{[normalized]4.5},0) -- (axis cs:{[normalized]4.5},6.95);
\node[font=\scriptsize, text=vizMuted, anchor=north] at (axis cs:{[normalized]2},7.25) {Grid instances};
\node[font=\scriptsize, text=vizMuted, anchor=north] at (axis cs:{[normalized]7.5},7.25) {Clustered (\texttt{tai}$n$\texttt{b}) instances};

% DNN root gap (%) = 100*(BKV - DNN)/BKV from Table tab:large
\addplot[fill=vizMist, draw=none] coordinates {
  (nug30,2.84) (sko42,3.02) (sko49,3.13) (tho40,5.82) (wil50,1.42)
  (tai25b,1.92) (tai30b,6.01) (tai35b,4.82) (tai40b,4.41) (tai50b,6.05) (tai60b,2.55)
};
\addlegendentry{$\DNN$ (4,000 it.)}

% DNN+ root gap (%) = 100*(BKV - DNN+)/BKV from Table tab:large
\addplot[fill=vizCobalt, draw=none] coordinates {
  (nug30,2.09) (sko42,2.03) (sko49,2.24) (tho40,4.11) (wil50,1.06)
  (tai25b,0.04) (tai30b,0.03) (tai35b,0.89) (tai40b,0.18) (tai50b,0.73) (tai60b,0.36)
};
\addlegendentry{$\DNNp$ (6,000 cut it.)}
\end{axis}
\end{tikzpicture}
\caption{Root optimality gaps to BKV for $\DNN$ and $\DNNp$ across the eleven
large grid and clustered QAPLIB instances of Table~\ref{tab:large}. Regional
triangle cuts close 25\%--33\% of the remaining gap on grids and 82\%--99.5\%
on \texttt{tai}$n$\texttt{b}.}\label{fig:gapclosure}
\end{figure}

Table~\ref{tab:large} compares $\DNN$ and $\DNNp$ at the root against the best
published root-relaxation lower bounds for eleven large grid and
\texttt{tai}$n$\texttt{b} benchmarks from QAPLIB. All published figures in the
table represent values of the plain DNN relaxation \eqref{eq:dnn} computed by
rPRSM \cite{graham}, Newton-bracketing (NB) \cite{kkt}, and BBCPOP
\cite{bbcpop}. Figure~\ref{fig:gapclosure} displays the resulting root gap
reduction visually across both problem families.

\begin{table}[t]\centering
\caption{Root lower bounds for large QAPLIB problems. BKV: best known value
(proved optimal in \cite{companion} for \texttt{tho40}, \texttt{wil50}, \texttt{tai50b}, \texttt{tai60b}, and
\texttt{sko42}). Published DNN bounds from \cite{graham} (rPRSM), \cite{kkt} (NB), and
\cite{bbcpop} (BBCPOP); --: not reported. $\DNN$ and $\DNNp$: certified bounds
of this paper without and with regional cuts, rounded up.
Gap: $(\mathrm{BKV}-\DNNp)/\mathrm{BKV}$; Closed:
$(\DNNp-\DNN)/(\mathrm{BKV}-\DNN)$, both computed from unrounded bounds before
integer rounding.}\label{tab:large}
\small\setlength{\tabcolsep}{3.5pt}
\begin{tabular}{lrrrrrrrr}
\toprule
Problem & BKV & rPRSM & NB & BBCPOP & $\DNN$ & $\DNNp$ & Gap & Closed\\
\midrule
\texttt{nug30} & 6,124 & -- & -- & 5,949 & 5,950 & 5,996 & 2.09\% & 27\%\\
\texttt{sko42} & 15,812 & 15,336 & 15,334 & 15,333 & 15,335 & 15,492 & 2.03\% & 33\%\\
\texttt{sko49} & 23,386 & 22,654 & 22,653 & 22,650 & 22,653 & 22,862 & 2.24\% & 28\%\\
\texttt{tho40} & 240,516 & 226,522 & 226,516 & 226,490 & 226,518 & 230,634 & 4.11\% & 29\%\\
\texttt{wil50} & 48,816 & 48,126 & 48,123 & 48,121 & 48,124 & 48,299 & 1.06\% & 25\%\\
\midrule
\texttt{tai25b} & 344,355,646 & -- & -- & -- & 337,736,748 & 344,227,915 & 0.04\% & 98\%\\
\texttt{tai30b} & 637,117,113 & -- & -- & 598,629,428 & 598,833,927 & 636,919,474 & 0.03\% & 99\%\\
\texttt{tai35b} & 283,315,445 & -- & 269,754,270 & 269,532,369 & 269,653,227 & 280,789,620 & 0.89\% & 82\%\\
\texttt{tai40b} & 637,250,948 & -- & 609,242,568 & 608,808,415 & 609,163,541 & 636,079,619 & 0.18\% & 96\%\\
\texttt{tai50b} & 458,821,517 & -- & 431,245,612 & 431,090,745 & 431,082,190 & 455,449,197 & 0.73\% & 88\%\\
\texttt{tai60b} & 608,215,054 & -- & 592,829,061 & -- & 592,687,738 & 606,041,781 & 0.36\% & 86\%\\
\bottomrule
\end{tabular}
\end{table}

The published DNN values were obtained by iterating first-order solvers to a
relative residual tolerance (typically $10^{-5}$) and evaluating a dual bound
at convergence, rounded up for integer data \cite{owx,graham,kkt,bbcpop}. Our
fixed-budget certified $\DNN$ column closely matches them (within 0.04\%, with
minor differences arising from the 4,000-iteration budget and numerical
procedures; on \texttt{nug30} and \texttt{tai30b} our 4,000-iteration bound
slightly exceeds BBCPOP). Adding regional cuts improves the bound on every
instance. On the six \texttt{tai}$n$\texttt{b} problems, $\DNNp$ closes 82\% to 99.5\% of the
remaining DNN gap, bringing every instance within 1\% of BKV. On the grid
problems, $\DNNp$ closes 25\% to 33\% of the gap: \texttt{wil50} drops from 1.42\% to
1.06\%, \texttt{sko49} from 3.14\% to 2.24\%, \texttt{sko42} from 3.02\% to 2.03\%, and \texttt{tho40}
from 5.82\% to 4.11\%. The share closed is smallest on \texttt{wil50}, whose flow matrix
is the densest (90\% nonzero, compared with 69\% on \texttt{sko49} and 40\% on \texttt{tho40}),
consistent with the observation of \cite{dmswz} that triangle inequalities on
partition relaxations yield their largest gains on sparse graphs. On all eight
instances with $n \ge 35$, $\DNNp$ exceeds the best published root-relaxation
lower bound we have found in the literature. (Stronger global bounds obtained
by branching appear in public benchmark logs: depth-one Newton-bracketing
bounds of $228{,}079$ on \texttt{tho40} and $595{,}752{,}237$ on
\texttt{tai60b} are both surpassed at the root alone by $\DNNp$, whereas
multi-thousand-node QapNB runs reach $22{,}941$ on \texttt{sko49} after
$4{,}235$ nodes and $48{,}397$ on \texttt{wil50} after $3{,}750$ nodes.)

The $\DNNp$ figures in Table~\ref{tab:large} do not represent the exact optimum
of the relaxation with all regional triangle inequalities: all eleven bounds
were still climbing slowly at iteration 6,000 (by $10^{-5}$ to $10^{-4}$ of BKV
over the final 500 iterations). Extending the cutting-plane phase to 20,000
iterations produced modest additional improvement under this continuation:
\texttt{wil50} rises from 48,299 to 48,303, \texttt{tho40} from 230,634 to
230,660, and \texttt{tai50b} from 455,449,197 to 455,919,511 (narrowing its gap
from 0.73\% to 0.63\%).

\subsection{Computational cost}

Table~\ref{tab:cost} reports iteration counts and single-core CPU times for the
bounds of Table~\ref{tab:large}. Averaged over a run, one cutting-plane
iteration of $\DNNp$ costs $1.0\times$ to $1.3\times$ an uncut $\DNN$ iteration
at the same dimension, so the extra bound strength is paid for primarily in
iterations rather than per-iteration overhead. By comparison, noting hardware
and stopping criterion differences, published times for the plain DNN
relaxation of \texttt{wil50} are 6,133~s (rPRSM \cite{graham}), roughly 13,000~s
(NB \cite{kkt}), and 67,000~s (BBCPOP \cite{bbcpop}), whereas the stronger
$\DNNp$ bound in Table~\ref{tab:large} required 1,166~s on one core.

\begin{table}[t]\centering
\caption{Iterations and single-core CPU seconds (Apple M2~Pro) for the root
bounds of Table~\ref{tab:large}. The $\DNNp$ figures include the initial uncut
solve; the final column gives mean time per $\DNNp$ iteration in
milliseconds.}\label{tab:cost}
\small
\begin{tabular}{lrrrrr}
\toprule
 & \multicolumn{2}{c}{$\DNN$} & \multicolumn{3}{c}{$\DNNp$}\\
Problem & Iterations & CPU s & Iterations & CPU s & ms/it.\\
\midrule
\texttt{nug30} & 4,000 & 43 & 6,200 & 84 & 14\\
\texttt{sko42} & 4,000 & 268 & 6,300 & 486 & 77\\
\texttt{sko49} & 4,000 & 551 & 6,300 & 1,011 & 160\\
\texttt{tho40} & 4,000 & 195 & 6,250 & 353 & 56\\
\texttt{wil50} & 4,000 & 563 & 6,300 & 1,166 & 185\\
\midrule
\texttt{tai25b} & 4,000 & 18 & 6,110 & 34 & 6\\
\texttt{tai30b} & 4,000 & 42 & 6,300 & 82 & 13\\
\texttt{tai35b} & 4,000 & 94 & 6,190 & 170 & 27\\
\texttt{tai40b} & 4,000 & 181 & 6,470 & 341 & 53\\
\texttt{tai50b} & 4,000 & 623 & 6,380 & 1,038 & 163\\
\texttt{tai60b} & 4,000 & 1,471 & 6,470 & 2,362 & 365\\
\bottomrule
\end{tabular}
\end{table}

% =========================================================================
\section{Conclusions}\label{sec:concl}
% =========================================================================

For over a decade, the facially reduced DNN relaxation \eqref{eq:dnn} stood as
the tightest lower bound computable for large quadratic assignment problems,
and published root-relaxation bounds across QAPLIB had converged on its value.
We have shown that this bound can be tightened at a per-iteration overhead of
$1.0\times$ to $1.3\times$. On structured instances, the slack of the DNN
relaxation lies not in triples of individual assignments but in aggregates
measuring how many facilities of a subset occupy a given region of locations.
When the regions come from a cut-semimetric decomposition of the distance
matrix, those aggregates are the exact quantities entering the objective,
necessary conditions for their binary integrality are enforced by regional
triangle inequalities linear in $Y$, and those inequalities can be enforced
inside a first-order splitting solver via moment-space Dykstra projections. At
the root, $\DNNp$ closes a quarter to a third of the remaining DNN gap on grid
instances up to $n = 50$ and 82\% to 99.5\% on Taillard's clustered instances
up to $n = 60$.

Equally important for branch and bound is that the bound is valid when stopped
early, inexpensive to restart, and hereditary across tree levels. Our
two-level Gilmore--Lawler certificate evaluated at the implied $R$-step
multiplier makes every iterate a valid lower bound in exact arithmetic with or
without cuts (numerically safeguarded in double precision), while
parent-to-child warm starting and cut-pool inheritance allow unfathomed parents
to accelerate and strengthen their children. The complete branch-and-bound
algorithm built on $\DNNp$---including optimality proofs for \texttt{tho40}, \texttt{wil50},
\texttt{tai50b}, \texttt{tai60b}, and \texttt{sko42}---is presented in \cite{companion}.

Several open questions remain. First, our reported $\DNNp$ values are
finite-budget certified bounds rather than the exact optima of the full
regional-triangle relaxation, whose exact limits remain to be determined.
Second, our regions exploit structure in the distance matrix $B$; finding
effective cutting-plane families for unstructured instances such as \texttt{tai}$n$\texttt{a}
(or exploiting the flow matrix $A$) remains open, and on the tested grids the
share of the gap closed by regional triangles was smallest on the densest flow
matrix. Third, our floating-point safety margins are backward-error bounds with
generous constants rather than formal interval arithmetic; evaluating each
fathoming certificate with directed rounding or interval arithmetic would close
that gap completely. Finally, because an ADMM iteration consists almost
entirely of dense single-precision level-3 linear algebra, the method is
naturally suited to graphics processors.

% =========================================================================
\appendix
\section{Floating-point safety}\label{sec:fp}
% =========================================================================

We assume IEEE binary64 arithmetic with round-to-nearest (unit roundoff
$u = 2^{-53}$ and smallest positive subnormal $\eta = 2^{-1074}$), an
accumulation type (\texttt{long double}) with a $p$-bit significand ($p = 64$
on x86-64 Linux; on Apple Silicon ARM64, where the root experiments of
Section~\ref{sec:results} were run, \texttt{long double} coincides with IEEE
binary64, so $p = 53$ and the margin formulas use the platform's actual
\texttt{LDBL\_MANT\_DIG}), and no overflow or underflow; any non-finite value
aborts certification. The safeguarded lower bound is computed as
$s + \GL(L + Z') - \varepsilon_{\text{fp}}$ (or, with cuts, \eqref{eq:certcuts}
minus $\varepsilon_{\text{fp}}$), rounded downward, where the subproblem inputs
and the floating-point margin $\varepsilon_{\text{fp}}$ account for three error
sources:
\begin{itemize}
\item[(o)] \emph{Subproblem reduction:} The shift $s$ and reduced linear term
  $C$---sums of products that can cancel---are replaced by guaranteed lower
  bounds (exact whenever all operands are multiples of $\tfrac{1}{2}$ and the
  sum of magnitudes lies below $2^{p-2}$, as for QAPLIB integer data;
  otherwise, the \texttt{long double} sum minus $(k + 2)\,2^{-p}\sum |t|$ over
  $k$ terms $t$, rounded downward). Because assignment variables are
  nonnegative, any lower bound for the lowered subproblem is valid for the
  exact subproblem.
\item[(i)] \emph{Semidefinite term:} The penalty $(m + 1)\lambda$ uses an upper
  bound $\lambda \ge \lmax(V^T Z' V)$ verified by Rump's criterion
  \cite{rump} at order $K = (m - 1)^2 + 1$. Set
  $g = (K + 1)u / \bigl(1 - (K + 1)u\bigr)$ (requiring $(K + 1)u < 1$ and
  $Kg / (1 - g) < 1$). If floating-point Cholesky factorization of
  $A = \delta I - S$ succeeds for the computed $S \approx V^T Z' V$, then
  \[
    \lmax(S) \le \delta + c + u\max_i |A_{ii}|,
    \qquad
    c = 1.25\,\frac{g/(1-g)}{1 - Kg/(1-g)}\,\tr(A)
        + 4K\bigl(2(K+1) + \max_i |A_{ii}|\bigr)\eta,
  \]
  where $\tr(A)$ is accumulated in \texttt{long double} and rounded upward, the
  factor $1.25$ provides slack for reciprocal scaling in BLAS/LAPACK, and
  $u\max_i |A_{ii}|$ covers rounding in forming $\delta I - S$. To this we add
  $64\,m\,u\,\|Z'\|_F$ to cover backward error in computing $S$ via Householder
  transforms rather than an exact basis $V$.
\item[(ii)] \emph{Lifted cost and assignment evaluation:} Each inner and outer
  linear assignment problem returns dual potentials $(\phi, \psi)$ whose sum
  $\sum_i \phi_i + \sum_j \psi_j$ bounds the assignment minimum below whenever
  $\phi_i + \psi_j \le c_{ij}$. Summation and rounding errors in forming
  $M = L + Z'$ (or $L + \sum_t \mu_t G_t + Z'$) and evaluating
  \eqref{eq:glbound} in \texttt{long double} are bounded by
  $8(m + 2)\,u\,\|M\|_1$---where $\|M\|_1 = \sum_{p,q} |M_{pq}|$ is the
  \emph{entrywise} $1$-norm---plus
  $(m + 2)\,u \sum_{(ij),(kl)} \tfrac{1}{2}(|a_{ik}b_{jl}| + |a_{ki}b_{lj}|)$
  for forming and scaling $L$ (extended by the magnitudes of any added cut
  terms, with $\sum_t \mu_t h_t$ rounded upward).
\end{itemize}
These margins are standard backward-error bounds with generous constants rather
than interval arithmetic, and not every constant is proved formally: the
$64\,m\,u\,\|Z'\|_F$ Householder allowance rests on a standard backward-error
argument and was checked empirically (observed errors at most
$2.1\,u\,\|Z'\|_F$). For integer problem data and incumbent $U$, any valid
lower bound strictly above $U - 1$ excludes a better integer solution; in
branch and bound, a node is fathomed when the safeguarded bound exceeds
$U - 1 + \epsilon_{\text{tol}}$ (with $\epsilon_{\text{tol}} = 0.05$ on QAPLIB
instances whose data and objective products are exact below $2^{53}$, and $0$
otherwise), and integer table entries are rounded up only after subtracting
$\varepsilon_{\text{fp}}$. The total margin scales linearly with problem
magnitude: roughly $10^{-7}$ in objective units on $m = 28$ grid subproblems
and proportionally larger on higher-scale instances such as
\texttt{tai}$n$\texttt{b}, still many orders of magnitude below unit integer
spacing and the $0.05$ fathoming cushion.

\section{Validation}\label{sec:validation}

Because an optimality proof in branch and bound depends directly on bound
validity, we subjected both the uncut $\DNN$ certificate and the regional-cut
extension $\DNNp$ to extensive independent verification.

\paragraph{Exhaustive and in-search checks.}
We verified $1{,}512$ certified $\DNN$ bounds across random instances and
subproblems with $m \le 8$ (spanning multiple families, linear terms, and tied
optima) against exact optima found by enumeration: no bound exceeded the
optimum, and no node fathomed with the cutoff equal to the optimum. Inside the
complete B\&B solver, a brute-force regression suite of $4{,}536$ runs on
random instances ($n \le 8$, eight parameter sets, three upper-bound modes)
passed with the $\DNN$ bound enabled at every depth, both with and without the
give-up rule. In prototype-comparison mode, the C++ implementation reproduced
an independent Python/NumPy prototype's certified values across $44$
checkpoints to a relative difference of $8.6 \times 10^{-8}$, and matched exact
fathoming decisions on solved \texttt{nug20} subproblems. Results are bitwise
reproducible across repeated runs on one machine, clean under Valgrind and
address/undefined-behavior/leak sanitizers, and consistent across serial,
checkpoint-resumed, and parallel executions under exact warm-state shipping.

\paragraph{Mathematical audit, stress tests, and adversarial arithmetic.}
Independent audits re-derived the face-basis identity (confirming
Lemma~\ref{lem:trace} for the Householder/rotation basis), Proposition~\ref{prop:cert}
for arbitrary sign of $\lmax(V^T Z' V)$, validity of \eqref{eq:glbound} for any
dual assignment potentials (independent of inner or outer LAP optimality), and
non-finite guards. Stress testing checked $2{,}592$ bounds on enumerated
instances ($m \le 7$, asymmetric and negative data, ties, magnitudes up to
$10^6$), $540$ warm-started children, an independent extended-precision audit
of the Householder face transforms (maximum error $2.1\,u\,\|Z\|_F$ against the
$64\,m\,u\,\|Z\|_F$ allowance), and $21{,}000$ random linear assignment
problems; minor defects surfaced during review (a loop edge case in Cholesky
retries, widened safety constants, an explicit finiteness check, and skipping
the bound without a finite incumbent) were fixed.

Adversarial testing then probed extreme inputs---magnitudes up to $10^9$ and
beyond, products exceeding $2^{53}$, signed, non-integer, asymmetric, rank-one,
constant, and zero matrices, and $m \in \{1,2,3\}$ subproblems---across roughly
$15{,}000$ bounds and $8{,}600$ solver runs checked against exact optima. On
ordinary data no bound was ever invalid, and the unmargined bound minus the
semidefinite term always stayed below the optimum by at least 1.6\% of the
rounding margin. Three subtle extreme-data failure modes were uncovered and
repaired: (i) for asymmetric $A$ and $B$, entries of $L$ can cancel two large
products, so the scaling margin was strengthened from $\sum|L|$ to the sum of
product magnitudes; (ii) integer data whose products exceed $2^{53}$ no longer
receive an integer fathoming tolerance; and (iii) because a single
extended-precision product such as $ab = 2^{64} + 2^{34} + 3$ paired with
$c = -(2^{64} + 2^{34})$ can round before cancelling, subproblem shifts and
linear terms are now lowered by item~(o) of Appendix~\ref{sec:fp}. All of these
adversarial cases are permanent regression tests (\texttt{tests/dnn\_test.py},
part~D) verified against exact rational optima. None of these extreme cases
occurs on nonnegative integer data with objectives below $2^{53}$, which
includes all of QAPLIB (even asymmetric families such as \texttt{bur26}).

\paragraph{Validation of regional cuts.}
The bound with regional cuts was checked against exact enumerated optima in
both forms: $84$ certified values on 12 random instances ($n = 7$) in the
subgradient form, and $12{,}656$ certified values across $77$ nodes of random
instances ($n = 7, 8, 9$) and \texttt{nug12} in the cutting-plane form; none exceeded
the optimum (the closest lay $1.2 \times 10^{-9}$ below it), and no run
fathomed at a cutoff equal to the optimum. An additional $240$ node checks and
$32$ root checks with arbitrary regions on small \texttt{tai}$n$\texttt{b} and random problems
produced zero violations, and the cut matrix assembled inside the moment-space
projection matched an independent explicit assembly entry-by-entry to a
relative $10^{-15}$. In the complete searches of Table~\ref{tab:trees}, no node
on the path to the optimal solution received a bound above the optimum, and
both \texttt{tai35b} and \texttt{tai40b} were solved a second time with an independent region
family, yielding the same optima (in 890 and 726 nodes, respectively).

\paragraph{Limitations.}
The certificate is a theorem in exact arithmetic (Propositions~\ref{prop:cert}
and~\ref{prop:certcuts} and \eqref{eq:glbound}). In floating point it relies on
the backward-error margins of Appendix~\ref{sec:fp} rather than formal interval
arithmetic, so the validation above provides strong empirical assurance rather
than a formally verified proof. For integer QAPLIB problems whose objectives
lie below $2^{53}$, the subproblem data are exact and a false fathom would
require a rounding error exceeding the $0.05$ fathoming cushion---five to six
orders of magnitude larger than any margin observed. For non-integer data
(where the tolerance is zero), validity rests solely on the margins, and
directed-rounding or interval evaluation of each fathoming certificate would be
preferable.

\section*{Acknowledgments}
The author extends his sincere thanks and gratitude to Kurt Anstreicher, Jeffrey
Linderoth, and Stephen Wright not only for useful suggestions regarding this
work, but for many years of mentorship and guidance.

\section*{Declaration on the Use of Artificial Intelligence}
During the development of the methods, software, and manuscript, the author
used large language model agents---specifically Claude (Anthropic; models Fable
5.2 and Opus 5.5), Codex (OpenAI; model GPT-6), and Gemini (Google; model
Neon)---under continuous author direction. These systems assisted with
exploring algorithmic variants (including regional cut constructions and
branching heuristics), software engineering for \cognac and \candor, designing
and analyzing computational experiments, drafting and revising manuscript text
from author guidance and repository records, and generating tables and plots
from archived run outputs.

No AI system is an author of this paper. No mathematical claim, citation, or
computational result relies on unverified AI output. All theorems, derivations,
and rounding analyses were checked directly by the author; every reported
optimality proof rests on numerically safeguarded lower bounds
(Appendix~\ref{sec:fp}) and exact integer re-evaluation of incumbent
permutations against the original QAPLIB data files; and all literature
citations and benchmark figures were verified against primary sources. The
author directed all technical and editorial decisions, reviewed and edited all
code and prose, and takes full responsibility for the accuracy, originality,
and integrity of this work.

The complete history of the work, including every commit, run log, and the
requests that led to each change, is public at
\url{https://github.com/natebrix/cognac}; commit identifiers for the results in
this paper are given on \url{https://nathanbrixius.com/cognac}.

\end{document}